\documentclass[11pt,a4paper]{article}
\usepackage[T1]{fontenc}
\usepackage{lmodern}
\usepackage{amsmath,amssymb,amsthm}
\usepackage[margin=2.9cm]{geometry}
\usepackage[hidelinks]{hyperref}
\hypersetup{pdftitle={Maximal operator spaces need not be locally reflexive},
  pdfauthor={Yafei Zhao, Zhe Dong, and Jicheng Tao}}
\numberwithin{equation}{section}
\newtheorem{theorem}{Theorem}[section]
\newtheorem{proposition}[theorem]{Proposition}
\newtheorem{lemma}[theorem]{Lemma}
\newtheorem{corollary}[theorem]{Corollary}
\newcommand{\Z}{\mathbb Z}
\newcommand{\F}{\mathbb F}
\newcommand{\C}{\mathbb C}
\newcommand{\R}{\mathbb R}
\newcommand{\N}{\mathbb N}
\newcommand{\SL}{\mathrm{SL}}
\newcommand{\cb}{\mathrm{cb}}
\newcommand{\Max}{\operatorname{MAX}}
\newcommand{\tr}{\operatorname{tr}}
\DeclareMathOperator{\diag}{diag}

\title{Maximal operator spaces need not be locally reflexive}
\author{Yafei Zhao, Zhe Dong\thanks{Corresponding author.}\hspace{0.7em}and Jicheng Tao}
\date{}

\begin{document}
\maketitle

\begin{abstract}
We show that \(\Max(B(\ell_2))\) is not \(\lambda\)-locally reflexive for
any finite \(\lambda\ge1\). This is a negative answer to the question
of whether every maximal operator space is locally reflexive. We also
construct a separable \(C^*\)-algebra in which \(K(\ell_2)\) is an uncomplemented
closed two-sided ideal. As a consequence, \(K(\ell_2)\) fails the mixed
separable extension property.
\end{abstract}



\section{Introduction}

In 2001, Oikhberg and Rosenthal asked whether every maximal operator
space is locally reflexive \cite{OikhbergRosenthal}. In the same
year, Johnson and Oikhberg
\cite{JohnsonOikhberg} wrote, ``It is not known whether every
maximal operator space is locally reflexive, or even has the LEP''
(local extension property).
Ozawa attributed the local reflexivity question to T.~Oikhberg and
showed that it suffices to consider \(\Max(B(\ell_2))\)
\cite{Ozawa}.
In 2003, Pisier singled out this case in his monograph
\cite{PisierBook}.

In 2004, Oikhberg showed that \(\Max(K(\ell_2))\) fails strong local
reflexivity and again listed local reflexivity of maximal operator
spaces as an open question
\cite{Oikhberg}.
In 2021, Pisier showed that if \(\Max(B(\ell_2))\) is \(1\)-locally
reflexive, then \(B(\ell_2)^{**}\) is remotely injective
\cite{PisierSeeminglyInjective}.

We answer Oikhberg's local reflexivity question in the negative.

\vspace{0.75em}
\begin{samepage}
\noindent\textbf{Main Theorem (Theorem~\ref{thm:main}).}
\emph{Let \(H\) be a separable infinite-dimensional Hilbert space. For every
finite \(\lambda\ge 1\), the operator space \(\Max(B(H))\) is not
\(\lambda\)-locally reflexive.}\par
\end{samepage}
\vspace{0.75em}

It follows from Theorem~\ref{thm:main} that not every maximal operator space is
locally reflexive. Thus condition \((\mathrm C2)\) in \cite{Ozawa} fails.
By its equivalence with \((\mathrm C2')\), some separable maximal operator space
with the metric approximation property fails local reflexivity.
By its equivalence with \((\mathrm C1')\), there is a separable
\(C^*\)-algebra \(A\) such that \(\Max(A)\) fails the
\(\lambda\)-operator local lifting property (\(\lambda\)-OLLP) for every
finite \(\lambda\ge1\). Since this holds for \(\lambda=1\), not every maximal
operator space has the \(1\)-OLLP (see Pisier~\cite{PisierOLLP}).

Ozawa observed that a negative answer to the local reflexivity question
implies the existence of a separable \(C^*\)-algebra containing an
uncomplemented ideal \(*\)-isomorphic to the compact operators \cite{Ozawa}.
In Theorem~\ref{thm:ideal} we construct a separable
\(C^*\)-algebra \(\mathcal A\) containing \(K(\ell_2)\) as a closed two-sided
ideal and prove that there is no bounded linear projection from \(\mathcal A\)
onto \(K(\ell_2)\).

The \(C^*\)-algebra constructed in Theorem~\ref{thm:ideal} also answers a
question of Oikhberg and Rosenthal about extensions of maps into \(K(\ell_2)\). A diagonal operator on \(\ell_2\) is compact
precisely when its diagonal belongs to \(c_0\). In 1941, Sobczyk
\cite{Sobczyk} proved that whenever \(E\) is a closed subspace of a
separable Banach space \(F\), every bounded linear map \(u\colon E\to c_0\) has
a linear extension to \(F\) of norm at most \(2\|u\|\).
By the operator-space Hahn--Banach theorem of Wittstock \cite{Wittstock},
every completely bounded map from an operator subspace into \(B(H)\) extends
to the ambient operator space with the same completely bounded norm.
If the prescribed values are compact, a further question is whether the range of
an extension can also be kept in \(K(H)\), even at the cost of
controlling only the ordinary norm.

In 2000, Rosenthal \cite{RosenthalCSEP} introduced the complete
separable extension property and studied the matrix analogue of \(c_0\),
\(K_0=(\bigoplus_{n\ge1}M_n)_{c_0}\). Here \(M_n\) is the algebra
of \(n\times n\) complex matrices, and the \(c_0\)-direct sum consists
of sequences \((x_n)\) with \(\sup_n\|x_n\|<\infty\) and \(\|x_n\|\to0\).
A separable operator space \(Z\) has the complete separable extension
property if, whenever \(X\subset Y\) are separable operator spaces, every
completely bounded map \(X\to Z\) extends to a completely bounded map
\(Y\to Z\).
By a result of Kirchberg
\cite{Kirchberg}, \(K_0\) fails this property
(see \cite{OikhbergRosenthal}). Block diagonal compression
is a completely contractive projection from \(K(\ell_2)\) onto \(K_0\),
so \(K(\ell_2)\) also fails this property.
In 2001, Oikhberg and Rosenthal \cite{OikhbergRosenthal} formulated the
weaker requirement as the \emph{mixed separable extension property}
(MSEP) and left the following question open.

\begin{quote}
\emph{If \(X\subset Y\) are separable operator spaces, does every
completely bounded map \(T\colon X\to K(\ell_2)\) extend to a bounded
linear map \(Y\to K(\ell_2)\)?}
\end{quote}

Oikhberg and Rosenthal proved that \(K(\ell_2)\) has MSEP if and only if
\(K_0\) has MSEP \cite{OikhbergRosenthal}.
If a separable operator space containing \(K(\ell_2)\) is locally
reflexive in the operator-space sense, it admits a completely bounded
projection onto \(K(\ell_2)\) \cite{OikhbergRosenthal}.
Arias and Rosenthal \cite{AriasRosenthal} put the corresponding question
for a separable \(C^*\)-algebra containing \(K(\ell_2)\) in the context
of linear liftings of quotient maps. Johnson and Oikhberg
\cite{JohnsonOikhberg} traced the bounded projection question to Kirchberg.

Taking \(X=K(\ell_2)\), \(Y=\mathcal A\) from Theorem~\ref{thm:ideal},
and \(T=\mathrm{id}_{K(\ell_2)}\) gives a counterexample to the MSEP
(Corollary~\ref{cor:msep}), since any bounded extension \(Y\to X\)
would be a projection onto \(K(\ell_2)\).
In Corollary~\ref{cor:calkin}, the short exact sequence for the quotient
\(C^*(\mathcal A,I)\to C^*(\mathcal A,I)/K(\ell_2)\) does not split as a
sequence of Banach spaces. This gives a negative answer to the compact-ideal case
of Problem~B of Arias and Rosenthal \cite{AriasRosenthal}
(see also Pisier \cite{PisierSeeminglyInjective}).

For convenience, we now recall the following definitions.
An operator space \(E\subset B(H)\) carries the matrix norms inherited from
\(M_r(B(H))=B(H^r)\).
For a linear map \(\mbox{\(u\colon E\to Y\)}\) between operator spaces, let
\(u_n=\mathrm{id}_{M_n}\otimes u\) denote its \(n\)-th amplification, so
\(u_n([x_{ij}])=[u(x_{ij})]\) and \mbox{\(\|u\|_{\cb}=\sup_{n\ge1}\|u_n\|\)}
(see \cite{EffrosRuan} and \cite{PisierBook}).

For a Banach space \(X\), the maximal operator space structure
\(\Max(X)\) is characterized by the isometric identification
\[
 \mathrm{CB}(\Max(X),Y)=B(X,Y)
\]
for every operator space \(Y\), where \(B(X,Y)\) denotes the space of bounded
linear maps from \(X\) to \(Y\), equipped with the operator norm
(see \cite{EffrosRuan}).

We identify \(X\) with its canonical image in \(X^{**}\).
We call an operator space \(X\)
\(\lambda\)-locally reflexive if, given finite-dimensional subspaces
\(E\subset X^{**}\) and \(F\subset X^*\) and \(\varepsilon>0\), there is
a linear map \(\mbox{\(u\colon E\to X\)}\) such that
\[
 \|u\|_{\cb}<\lambda+\varepsilon,\qquad
 u|_{E\cap X}=\mathrm{id}_{E\cap X},\qquad
 \langle u(x),f\rangle=\langle x,f\rangle
 \quad(x\in E,\ f\in F).
\]
We call \(X\) locally reflexive if such a finite \(\lambda\) exists.
Following Oikhberg~\cite{Oikhberg}, we call \(X\)
\(\lambda\)-strongly locally reflexive if \(u\) can always
be chosen injective with \(\mbox{\(\|u^{-1}\colon u(E)\to E\|_{\cb}\le\lambda+\varepsilon\)}\).

Following Ozawa~\cite{Ozawa}, we say that an operator space \(X\) has the
\(\lambda\)-OLLP if, for every \(C^*\)-algebra \(\mathcal A\), every closed
two-sided ideal \(\mathcal I\subset\mathcal A\) with quotient map
\(\mbox{\(q\colon\mathcal A\to\mathcal A/\mathcal I\)}\), every complete
contraction \(\mbox{\(u\colon X\to\mathcal A/\mathcal I\)}\), and every
finite-dimensional subspace \(E\subset X\), there is a lifting
\(\mbox{\(\widetilde u\colon E\to\mathcal A\)}\) such that
\(q\circ\widetilde u=u|_E\) and \(\|\widetilde u\|_{\cb}\le\lambda\).
We say that \(X\) has the OLLP if it has the
\(\lambda\)-OLLP for some finite \(\lambda\).

\section{Proof of the main theorem}

\paragraph{A discrete divergence equation.}
Let \(\Gamma=\SL_3(\Z)\) and let
\[
 S=\{I\}\cup\{I\pm E_{ij}:1\le i,j\le 3,\ i\neq j\}.
\]
Here \(I\) denotes the \(3\times 3\) identity matrix.
There are six ordered pairs \((i,j)\) with \(i\neq j\) and two choices of sign
for each, so together with \(I\) we have \(d:=|S|=1+2\cdot 6=13\).
Since \(S\) generates \(\Gamma\) and \(\Gamma\) has
property~\textup{(T)}, the pair \((\Gamma,S)\) has a positive Kazhdan
constant \(\kappa\). Thus for every unitary representation
\((\pi,\mathcal H_\pi)\) without nonzero invariant vectors and every
\(v\in\mathcal H_\pi\),
\begin{equation}\label{eq:kazhdan}
 \max_{s\in S}\|\pi(s)v-v\|\ge\kappa\|v\|.
\end{equation}
Kassabov provides an explicit lower bound for the elementary generating set
\(S\setminus\{I\}\) \cite{Kassabov}. Adjoining \(I\) leaves the maximum
in~\eqref{eq:kazhdan} unchanged.

For an odd prime \(p\), let \(X_p=\F_p^3\setminus\{0\}\) and
\(N_p=|X_p|=p^3-1\). The group \(\Gamma\) acts on \(X_p\) through
\(\SL_3(\F_p)\), which is generated by the images of the elementary matrices
and is transitive on \(X_p\). The associated permutation representation
\(u_p\) on \(\ell_2(X_p)\) is given by \(u_p(g)e_x=e_{gx}\) on the
canonical orthonormal basis.

Since \(p\) is odd, \(x\neq -x\) for every \(x\in X_p\), so the points of
\(X_p\) split into pairs \(\{x,-x\}\). Assigning opposite signs to the two
points of each pair determines a function
\(\mbox{\(\chi_p\colon X_p\to\{-1,1\}\)}\)
with \(\chi_p(-x)=-\chi_p(x)\) and \(\sum_{x\in X_p}\chi_p(x)=0\).
Since \(\lvert\F_2^3\setminus\{0\}\rvert=7\), every such function
\(\mbox{\(\chi\colon\F_2^3\setminus\{0\}\to\{-1,1\}\)}\)
has \(\sum_{x}\chi(x)\ne 0\).
Let \(D_p=\diag(\chi_p)\). Then \(D_p^*=D_p\) and \(D_p^2=1\).
Ozawa used permutation representations and diagonal sign matrices on the
finite projective planes \(\mathbb P^2(\F_p)\) \cite{OzawaNA}. On \(X_p\),
the pairing of \(x\) with \(-x\) gives \(\operatorname{Tr}(D_p)=0\) for every odd \(p\).

Let \(q\) and \(p\) be distinct odd primes, and let \(Z=X_q\times X_p\).
By the Chinese remainder theorem, each pair \((I+aE_{ij},I)\) or
\((I,I+bE_{ij})\), with \(i\ne j\), \(a\in\F_q\) and \(b\in\F_p\),
is the image of an elementary matrix in \(\Gamma\). These pairs generate
\(\SL_3(\F_q)\times\SL_3(\F_p)\), so reduction modulo \(q\) and \(p\)
maps \(\Gamma\) onto the full product. Since each factor acts transitively
on its nonzero vectors,
the diagonal action \(g(x,y)=(gx,gy)\) of \(\Gamma\) on \(Z\) is transitive.
Its permutation representation \(w=u_q\otimes u_p\) on \(\ell_2(Z)\)
therefore has only the constant functions as invariant vectors.
For \(c(x,y)=\chi_q(x)\chi_p(y)\), we have
\(\sum_Z c=(\sum_{X_q}\chi_q)(\sum_{X_p}\chi_p)=0\).

\begin{lemma}\label{lem:coboundary}
Let \(L=2d(d+1)/\kappa^2\), independent of \(q\) and \(p\).
There are functions \(\mbox{\(h_s\colon Z\to\R\)}\), indexed by \(s\in S\), such that
\begin{equation}\label{eq:coboundary}
 \sum_{s\in S}h_s=0,
 \qquad
 \frac1d\sum_{s\in S}h_s(s^{-1}z)=c(z),
 \qquad
 \|h_s\|_\infty\le L.
\end{equation}
Regarding \(h_s(z)\) as a flow on the directed edge \(z\to sz\), the
normalized net inflow at \(z\) is
\(d^{-1}\sum_{s\in S}\bigl(h_s(s^{-1}z)-h_s(z)\bigr)=c(z)\).
\end{lemma}

\begin{proof}
With counting measure, let \(\pi\) be the restriction of
\(w\) to \(\ell_2^0(Z)=\mathbf 1^\perp\). By transitivity, \(\pi\) has no nonzero
invariant vector. For \(E\subset Z\) with \(|E|\le|Z|/2\), let
\(v=1_E-(|E|/|Z|)\mathbf 1\). Then \(v\in\ell_2^0(Z)\)
and \(\|v\|_2^2=|E|(1-|E|/|Z|)\ge|E|/2\). Since the action preserves
counting measure, we have
\[
 \|\pi(s)v-v\|_2^2=|sE\mathbin{\triangle}E|
 =\|1_E\circ s-1_E\|_1 .
\]
By~\eqref{eq:kazhdan}, there is an \(s\in S\) with
\(\|1_E\circ s-1_E\|_1\ge\kappa^2|E|/2\). Averaging over the \(d\) generators, we have
\begin{equation}\label{eq:expansion}
 |E|\le\frac{2d}{\kappa^2}\,\frac1d\sum_{s\in S}\|1_E\circ s-1_E\|_1.
\end{equation}

For every \(E\subset Z\), the identities \(\sum_Z c=0\) and \(|c|=1\) imply
\(\bigl|\sum_{z\in E}c(z)\bigr|\le\min\{|E|,|Z\setminus E|\}\).
The bound~\eqref{eq:expansion}, applied to the smaller of \(E\) and
\(Z\setminus E\), estimates this minimum by the right-hand side
of~\eqref{eq:expansion}, which is the same for both sets. Given
\(\mbox{\(f\colon Z\to\R\)}\), let \(u=f-\min_Z f\) and
\(E_t=\{z:u(z)>t\}\). The layer-cake representation
and the discrete coarea formula \cite{BaudierGartlandSchlumprecht}
produce
\[
 \sum_{z\in Z}c(z)f(z)=\int_0^\infty\sum_{z\in E_t}c(z)\,dt,
 \qquad
 \int_0^\infty\|1_{E_t}\circ s-1_{E_t}\|_1\,dt=\|f\circ s-f\|_1.
\]
Indeed, the constant \(\min_Z f\) pairs to zero with \(c\), and for each
\(z\) the two indicators differ on an interval of length \(|u(sz)-u(z)|\).
Integrating the preceding bound for \(E_t\), we obtain
\begin{equation}\label{eq:poincare}
 \Bigl|\sum_z c(z)f(z)\Bigr|
 \le\frac{2d}{\kappa^2}\,\frac1d\sum_{s\in S}\|f\circ s-f\|_1.
\end{equation}

Let \(\R^{S\times Z}\) carry the norm
\(\|a\|_1=d^{-1}\sum_{s,z}|a(s,z)|\), and let
\((\nabla f)(s,z)=f(sz)-f(z)\). By~\eqref{eq:poincare}, the functional
\(\nabla f\mapsto\sum_z c(z)f(z)\) is well defined on the range of
\(\nabla\) and has norm at most \(2d/\kappa^2\). The Hahn--Banach theorem
and \(\ell_1\)--\(\ell_\infty\) duality therefore produce
\(\mbox{\(\psi\colon S\times Z\to\R\)}\) with
\(\|\psi\|_\infty\le 2d/\kappa^2\) and
\[
 \frac1d\sum_{s,z}\psi(s,z)\bigl(f(sz)-f(z)\bigr)
 =\sum_z c(z)f(z)
\]
for every \(f\). Comparing coefficients, we have
\[
 \frac1d\sum_{s\in S}\bigl(\psi(s,s^{-1}z)-\psi(s,z)\bigr)=c(z).
\]
Let \(h_s=\psi(s,\cdot)\) for \(s\ne I\) and
\(h_I=-\sum_{s\ne I}h_s\), so that \(\sum_s h_s=0\). The term with \(s=I\)
in the preceding difference is zero. Hence
\[
 \sum_{s\in S} h_s(s^{-1}z)
 =\sum_{s\ne I}\bigl(\psi(s,s^{-1}z)-\psi(s,z)\bigr)=d\,c(z).
\]
For \(s\ne I\) the bound is \(\|h_s\|_\infty\le 2d/\kappa^2\), and
\(\|h_I\|_\infty\le(d-1)2d/\kappa^2\le L\).
\end{proof}

For \(q=p\), each \(s\) permutes the diagonal orbit
\(\Delta=\{(x,x):x\in X_p\}\). Thus summing the second identity
in~\eqref{eq:coboundary} over \(\Delta\) would produce
\[
 |X_p|=\sum_{z\in\Delta}c(z)
 =\frac1d\sum_{z\in\Delta}\sum_{s\in S}h_s(z)=0.
\]

\paragraph{Operators on \texorpdfstring{\(\ell_2(S^R)\)}{l2(S^R)}.}
Let \(R\ge 1\) be an integer, and let \(\Omega=S^R\) and \(k=d^R\).
A word \(\omega=(s_1,\ldots,s_R)\) of length \(R\) in \(S\) determines the group element
\(g_\omega=s_R\cdots s_1\), with later letters acting on the left and
\(g_{\varnothing}=I\). For a
prefix \(\alpha\), let \(v_\alpha\in\ell_2(\Omega)\) denote the normalized
indicator of the words extending \(\alpha\). Let \(P_j\) be the orthogonal
projection onto the span of \(\{v_\alpha:|\alpha|=j\}\), and let
\(Q_j=P_{j+1}-P_j\).

For \(z\in Z\), let \(H_z\) be the self-adjoint operator
\begin{equation}\label{eq:Hz}
 H_z=\sum_{j=0}^{R-1}\sum_{|\alpha|=j}\sum_{s\in S}
 h_s(g_\alpha z)\,v_{\alpha s}v_{\alpha s}^*
\end{equation}
on \(\ell_2(\Omega)\). Here \(v_{\alpha s}v_{\alpha s}^*\) denotes the
orthogonal projection onto \(\C v_{\alpha s}\).

\begin{lemma}\label{lem:pathnorm}
For every \(z\in Z\),
\[
 \|H_z\|\le 2L\sqrt R.
\]
\end{lemma}

\begin{proof}
Let \(H_z=\sum_{j=0}^{R-1}B_j\) be the decomposition in~\eqref{eq:Hz}.
Each length-\(j\) cylinder is the disjoint union of its \(d\) children
of equal size. Thus \(v_\alpha=d^{-1/2}\sum_s v_{\alpha s}\) and
\(P_jv_{\alpha s}=d^{-1/2}v_\alpha\). Compressing the level-\(j\) sum, we obtain
\[
 P_j B_j P_j=\frac1d\sum_{|\alpha|=j}
   \Bigl(\sum_{s\in S}h_s(g_\alpha z)\Bigr)v_\alpha v_\alpha^*=0
\]
by~\eqref{eq:coboundary}. Since \(B_j=P_{j+1}B_jP_{j+1}\) and
\(P_{j+1}=P_j+Q_j\), for a unit vector \(\xi\) we obtain
\[
 \langle B_j\xi,\xi\rangle
 =\langle B_j\xi,Q_j\xi\rangle+\langle B_jQ_j\xi,P_j\xi\rangle.
\]
For each fixed \(j\), the cylinder vectors at level \(j+1\) form an
orthonormal family, and the coefficients have absolute value at most
\(L\), so \(\|B_j\|\le L\). Each term has absolute value at most
\(L\|Q_j\xi\|\). Therefore we have
\[
 |\langle H_z\xi,\xi\rangle|
 \le 2L\sum_{j=0}^{R-1}\|Q_j\xi\|
 \le 2L\sqrt R,
\]
where Cauchy--Schwarz applies since
\(\sum_j\|Q_j\xi\|^2=\|(P_R-P_0)\xi\|^2\le1\) by orthogonality.
Since \(H_z\) is
self-adjoint, its operator norm equals its numerical radius.
\end{proof}

Let \(U=d^{-1}\sum_{s\in S}w(s)\) on \(\ell_2(Z)\). Since \(S\) is symmetric,
\(U^*=U\). Let \(J\colon\ell_2(Z)\to\ell_2(\Omega)\otimes\ell_2(Z)\) be the isometry
\[
 J\xi=k^{-1/2}\sum_{\omega\in\Omega}e_\omega\otimes w(g_\omega)^*\xi,
\]
and let \(\mathcal H=\sum_{z\in Z} H_z\otimes e_{zz}\), where \(e_{zz}\)
is the projection onto \(\C e_z\) in \(\ell_2(Z)\).

\begin{lemma}\label{lem:identity}
Let \(D_q\otimes D_p\) denote multiplication by \(c\) on \(\ell_2(Z)\). Then
\[
 J^*\mathcal H J
 =\sum_{l=0}^{R-1}U^l(D_q\otimes D_p)(U^*)^l,
\]
where the terms in~\eqref{eq:Hz} with \(|\alpha|=j\) contribute the
summand with \(l=R-1-j\).
\end{lemma}

\begin{proof}
Let \(M_f\) denote multiplication by \(f\) on \(\ell_2(Z)\). Let \(\alpha\)
be a prefix of length \(j\), let \(s\in S\), and let \(l=R-j-1\).
Each word extending \(\alpha s\) is of the form \(\alpha s\tau\) with
\(\tau\in S^l\) and \(g_{\alpha s\tau}=g_\tau s g_\alpha\).
The vector \(v_{\alpha s}\) has value \(d^{-l/2}\) on these \(d^l\) words.
It follows from the definition of \(J\) that
\[
 \begin{aligned}
 (v_{\alpha s}^*\otimes 1)J
 &=d^{-(R+l)/2}\sum_{\tau\in S^l}
       w(g_\alpha)^*w(s)^*w(g_\tau)^*\\
 &=d^{-(j+1)/2}w(g_\alpha)^*w(s)^*(U^*)^l.
 \end{aligned}
\]
Here \(d^{-l}\sum_{\tau\in S^l}w(g_\tau)=U^l\), also for \(l=0\).
The \((\alpha,s)\) term of \(\mathcal H\) is
\(v_{\alpha s}v_{\alpha s}^*\otimes M_{h_s\circ g_\alpha}\).
Since \(w(g)M_fw(g)^*=M_{f\circ g^{-1}}\), its compression by \(J\) is
\[
 d^{-(j+1)}U^l\,w(s)M_{h_s}w(s)^*(U^*)^l
 =d^{-(j+1)}U^l M_{h_s\circ s^{-1}}(U^*)^l .
\]
This expression is independent of \(\alpha\). Summing over the \(d^j\)
prefixes and then over \(s\) leaves the middle factor
\(d^{-1}\sum_s M_{h_s\circ s^{-1}}=M_c=D_q\otimes D_p\)
by~\eqref{eq:coboundary}. This is the asserted term for each level \(j\).
Summing over \(j=0,\ldots,R-1\) proves the identity.
\end{proof}

Since \(U=d^{-1}\sum_{s\in S}w(s)\), we have
\begin{equation}\label{eq:word}
 U^l(D_q\otimes D_p)(U^*)^l
 =\frac1{d^{2l}}\sum_{a,b\in S^l}
 b^{(q)}_{g_a,g_b}\otimes b^{(p)}_{g_a,g_b},
\end{equation}
where \(b^{(t)}_{g,h}=u_t(g)D_tu_t(h)^*\). Each matrix \(b^{(t)}_{g,h}\) is
real and orthogonal.

\paragraph{The amplification lower bound.}
Let \(R\ge1\), let \(k=d^R\), let \(p\) be an odd prime, and let \(F\)
be a nonempty set of odd primes distinct from \(p\). Let \(M_F=\prod_{q\in F}M_{N_q}\)
be the \(\ell_\infty\)-direct product, with
\(\|(a_q)_{q\in F}\|=\sup_{q\in F}\|a_q\|\). Let
\(\mathcal W_{<R}=\{g_a:a\in S^l,\ 0\le l<R\}\), and let
\(b_{g,h}=(b^{(q)}_{g,h})_{q\in F}\).
For each \(q\in F\), let \(H_{(x,y)}\) be the operator in \eqref{eq:Hz} for the
functions \(h_s\) from Lemma~\ref{lem:coboundary} on \(X_q\times X_p\).
For \(y\in X_p\), let \(W_y=[A_{\omega\eta y}]_{\omega,\eta\in\Omega}\)
have coordinates
\begin{equation*}
 A_{\omega\eta y}^{(q)}=
 u_q(g_\omega)\,
 \diag_{x\in X_q}\bigl((H_{(x,y)})_{\omega\eta}\bigr)\,
 u_q(g_\eta)^*.
\end{equation*}
The unitary \(\sum_\omega e_{\omega\omega}\otimes u_q(g_\omega)\)
conjugates \(\sum_{x\in X_q}H_{(x,y)}\otimes e_{xx}\) to \(W_y^{(q)}\).
Thus \(W_y\in M_k(M_F)\) and \(\|W_y\|\le 2L\sqrt R\) by
Lemma~\ref{lem:pathnorm}.

\begin{theorem}\label{thm:finite}
Let \(E_0\subset M_F\) be a linear subspace containing the tuples
\(b_{g,h}\) for \(g,h\in\mathcal W_{<R}\) and all entries \(A_{\omega\eta y}\).
For a bounded linear map \(\mbox{\(T\colon E_0\to M_{N_p}\)}\), let
\[
 M=\|T_k\|,
 \qquad
 \varepsilon=\max_{g,h\in\mathcal W_{<R}}\|T(b_{g,h})-b^{(p)}_{g,h}\|.
\]
Then \((1-\varepsilon)\sqrt R\le 2LM\).
\end{theorem}

\begin{proof}
Let \(n=N_p\), and let \(e_{ij}^{(p)}=e_i e_j^*\) denote
the matrix units in the standard basis indexed by \(X_p\). In the
algebraic tensor product \(E_0\otimes M_n\) we have
\[
 \frac1k\sum_{\omega,\eta\in\Omega}\sum_{y\in X_p}
 A_{\omega\eta y}\otimes e_{g_\omega y,g_\eta y}^{(p)}
 =
 \sum_{l=0}^{R-1}\frac1{d^{2l}}\sum_{a,b\in S^l}
 b_{g_a,g_b}\otimes b^{(p)}_{g_a,g_b}.
\]
Indeed, for each \(q\in F\), the right-hand side at \(q\) equals
\(J^*\mathcal H J\) by Lemma~\ref{lem:identity} and~\eqref{eq:word}.
Let \(\mathcal H_{\omega\eta}\) denote the \((\omega,\eta)\) block. Then
\[
 J^*\mathcal H J=\frac1k\sum_{\omega,\eta}
    w(g_\omega)\mathcal H_{\omega\eta}w(g_\eta)^*,\qquad
 \mathcal H_{\omega\eta}=\sum_{y\in X_p}
    \diag_{x\in X_q}\bigl((H_{(x,y)})_{\omega\eta}\bigr)\otimes e_{yy}^{(p)} .
\]
After multiplication by \(w(g_\omega)\) on the left and \(w(g_\eta)^*\)
on the right, the first tensor factor of the \(y\)-summand is
\(A_{\omega\eta y}^{(q)}\) by definition. The second is
\(u_p(g_\omega)e_{yy}^{(p)}u_p(g_\eta)^*=e_{g_\omega y,g_\eta y}^{(p)}\).
This gives the left-hand side at \(q\).
Equality at every \(q\) implies equality in \(E_0\otimes M_n\), since each
of its \(n^2\) matrix entries is a tuple in \(E_0\).

Let \(\tr_n=n^{-1}\operatorname{Tr}\) be the normalized trace on \(M_n\).
The linear functional
\(\Lambda_T(a\otimes m)=\tr_n(m^{\mathsf T}T(a))\), with transpose in
the standard basis, sends \(a\otimes e_{ij}^{(p)}\) to \(T(a)_{ij}/n\).
Each \(b^{(p)}_{g,h}\) is real, so its transpose is its adjoint.
Let \(\zeta_y=k^{-1/2}\sum_{\omega}e_\omega\otimes e_{g_\omega y}\).
The \((\omega,\eta)\) block of \(T_k(W_y)\) is \(T(A_{\omega\eta y})\), so
\[
 \zeta_y^*T_k(W_y)\zeta_y
 =\frac1k\sum_{\omega,\eta}
      T(A_{\omega\eta y})_{g_\omega y,g_\eta y}.
\]
Applying the functional \(\Lambda_T\) to the tensor identity, we obtain
\begin{equation}\label{eq:matrixid}
 \frac1{N_p}\sum_{y\in X_p}
 \zeta_y^*T_k(W_y)\zeta_y
 =\sum_{l=0}^{R-1}\frac1{d^{2l}}\sum_{a,b\in S^l}
 \tr_{N_p}\!\left(
  \bigl(b^{(p)}_{g_a,g_b}\bigr)^*T(b_{g_a,g_b})
 \right).
\end{equation}
Since \(\|\zeta_y\|=1\) and \(\|W_y\|\le 2L\sqrt R\), the left-hand side
of~\eqref{eq:matrixid} has absolute value at most \(2L\sqrt R\,M\).
On the right, unitarity of \(b^{(p)}_{g,h}\) and \(\|\tr_{N_p}\|=1\) imply
\[
 \left|\tr_{N_p}\!\left(
  \bigl(b^{(p)}_{g,h}\bigr)^*T(b_{g,h})
 \right)-1\right|
 \le \bigl\|T(b_{g,h})-b^{(p)}_{g,h}\bigr\|\le\varepsilon.
\]
Each trace has real part at least \(1-\varepsilon\). For each \(l\) the
\(d^{2l}\) pairs \((a,b)\) have total weight one. Summing over \(l\), we obtain
\(R(1-\varepsilon)\le 2L\sqrt R\,M\), and dividing by \(\sqrt R\), we obtain the claim.
\end{proof}

The matrix level \(k=d^R\) and the set \(\mathcal W_{<R}\) of group elements
depend only on \(R\), and the estimate is uniform in \(p\) and \(F\).

\paragraph{A separable \(C^*\)-algebra.}
Let \(G=\bigoplus_p\ell_2(X_p)\), the sum running over all odd primes, and
let \(H=\ell_2(\N)\otimes G\). We represent \(\mathcal P=\prod_p M_{N_p}\)
on \(G\) by coordinatewise action, \((a_p)_p(\xi_p)_p=(a_p\xi_p)_p\).
Let \(b_{g,h}\in\mathcal P\) denote the tuple of all matrices \(b^{(p)}_{g,h}\).
For each ordered pair of distinct odd primes \((q,p)\), let the functions
\(h_s\) be those from Lemma~\ref{lem:coboundary} on \(X_q\times X_p\).
For \(R\ge1\), an odd prime \(p\) and \(y\in X_p\), let \(F\) be the
set of all odd primes other than \(p\). Let
\(W_{R,p,y}\in M_{d^R}(\mathcal P)\) be the matrix whose \(q\)-th coordinate
is \(W_y^{(q)}\) for \(q\ne p\) and whose \(p\)-th coordinate is zero.

Let \(\mathcal D\subset\mathcal P\) be the \(C^*\)-algebra generated by the
\(c_0\)-sum \(\bigoplus_p^{c_0}M_{N_p}\), by all tuples \(b_{g,h}\), and by
all entries of all \(W_{R,p,y}\). The \(c_0\)-sum is generated by
countably many matrix units. The tuples \(b_{g,h}\) are indexed by the
countable set \(\Gamma^2\). For each \((R,p)\), the matrices
\(W_{R,p,y}\), \(y\in X_p\), have only finitely many entries in total.
Thus \(\mathcal D\) is separable.
It contains the identity since \(b_{I,I}^*b_{I,I}=1\). Let
\begin{equation}\label{eq:A}
 \mathcal A
 =C^*\bigl(K(H),\,K(\ell_2(\N))\otimes_{\min}\mathcal D\bigr)
 \subset B(H).
\end{equation}
For each \(k\) let \(\mbox{\(i_k\colon M_k(\mathcal D)\to\mathcal A\)}\)
be the embedding into the upper-left \(k\times k\) corner on
\(\ell_2(\N)\). Let \(E_{k,p}\) denote the projection onto
\(\C^k\otimes\ell_2(X_p)\). For fixed \(k\), these finite-rank
projections are pairwise orthogonal as \(p\) varies.

\begin{proposition}\label{prop:lower}
Let \(\mbox{\(\Phi\colon\mathcal A\to B(H)\)}\) be bounded and linear, with
\(\Phi|_{K(H)}=0\). Let \(R\ge 1\) and \(k=d^R\), and let
\[
 a_{ijgh}=i_k(e_{ij}\otimes b_{g,h}),\qquad
 1\le i,j\le k,\quad g,h\in\mathcal W_{<R}.
\]
Let
\[
 \delta=\max_{\substack{1\le i,j\le k\\ g,h\in\mathcal W_{<R}}}
 \bigl\|\Phi(a_{ijgh})-a_{ijgh}\bigr\|_{\mathrm{ess}},
\]
where \(\|x\|_{\mathrm{ess}}=\|\pi(x)\|\) is the essential norm and
\(\mbox{\(\pi\colon B(H)\to B(H)/K(H)\)}\) is the quotient map. Then
\[
 \|\Phi\|\ge\frac{(1-\delta)\sqrt R}{2L}.
\]
\end{proposition}

\begin{proof}
For fixed \(k\), orthogonality implies
\(\sum_p\|E_{k,p}\xi\|^2\le\|\xi\|^2\) for every \(\xi\in H\).
Thus \(E_{k,p}\to0\) strongly. The convergence is uniform on the unit ball
of each finite-dimensional subspace, so \(\|E_{k,p}C\|\to0\) first for
finite-rank \(C\), then by norm approximation for every \(C\in K(H)\).
Compressing \(x=(x-C)+C\), we obtain
\[
 \limsup_{p\to\infty}\|E_{k,p}xE_{k,p}\|
 \le\inf_{C\in K(H)}\|x-C\|=\|\pi(x)\|.
\]
Suppose \(\eta>0\). The preceding estimate, applied to each of the finitely many
operators \(x=\Phi(a_{ijgh})-a_{ijgh}\), shows that for all sufficiently large odd
primes \(p\), we have \(\|E_{k,p}xE_{k,p}\|<\delta+\eta\) simultaneously
for all \(i,j,g,h\). Let \(p\) be such a prime.

Let \(z_p\in\mathcal D\) denote the central projection supported at \(p\)
with value \(I_{N_p}\) there. The image \(i_k(M_k(z_p\mathcal D))\) is
supported on \(\C^k\otimes\ell_2(X_p)\), so it lies in \(K(H)\).
Since \(\Phi\) vanishes on \(K(H)\), the compression
\[
 V(z)=E_{k,p}\Phi(i_k(z))E_{k,p},
 \qquad z\in M_k(\mathcal D),
\]
vanishes on \(M_k(z_p\mathcal D)\) and satisfies \(\|V\|\le\|\Phi\|\).
Under the identification \(E_{k,p}H=\C^k\otimes\ell_2(X_p)\), the
compression of \(a_{ijgh}\) is \(e_{ij}\otimes b^{(p)}_{g,h}\). Thus
\[
 \|V(e_{ij}\otimes b_{g,h})-e_{ij}\otimes b^{(p)}_{g,h}\|<\delta+\eta .
\]
Let \(G_k\) be the finite group of \(k\times k\) signed permutation matrices.
The average
\[
 \widetilde V(z)
 =\frac1{|G_k|^2}\sum_{u,v\in G_k}
 (u^*\otimes 1)\,V\bigl((u\otimes 1)z(v\otimes 1)\bigr)\,(v^*\otimes 1)
\]
has norm at most \(\|\Phi\|\) since all the multipliers are unitary.
For \(a,b\in G_k\), reindexing the sum by \((u,v)\mapsto(ua,bv)\), we obtain
\(\widetilde V((a\otimes1)z(b\otimes1))
=(a\otimes1)\widetilde V(z)(b\otimes1)\). The span of \(G_k\) is an
algebra containing the permutation matrices and each diagonal matrix unit
\(e_{ii}=\tfrac12(I-(I-2e_{ii}))\). Hence it contains every matrix unit.
Thus \(\widetilde V\) is an \(M_k\)-bimodule map. Its value on
\(e_{11}\otimes a\) belongs to the \(e_{11}\)-corner, so it has the form
\(e_{11}\otimes T(a)\). Multiplication on the left by \(e_{i1}\) and on
the right by \(e_{1j}\) produces
\(\widetilde V(e_{ij}\otimes a)=e_{ij}\otimes T(a)\). Consequently
\[
 T\colon\mathcal D\to M_{N_p},
 \qquad
 \|T_k\|=\|\widetilde V\|\le\|\Phi\|.
\]
For each \(u,v\in G_k\), \(ue_{11}v\) is a signed matrix unit. The
compressed error bound therefore applies to
\(V(ue_{11}v\otimes b_{g,h})-ue_{11}v\otimes b^{(p)}_{g,h}\).
Multiplying by \(u^*\) and \(v^*\) on the matrix factor and averaging
shows that \(\|T(b_{g,h})-b^{(p)}_{g,h}\|\le\delta+\eta\) for every
\(g,h\in\mathcal W_{<R}\).

Since every left and right matrix multiplier preserves \(M_k(z_p\mathcal D)\),
the average \(\widetilde V\) still vanishes there. Thus \(T(z_p b)=0\)
for \(b\in\mathcal D\). Coordinate restriction to \(q\ne p\) identifies
\(E_0=(1-z_p)\mathcal D\) completely isometrically with a subspace of
\(\prod_{q\ne p}M_{N_q}\). This subspace contains the tuples
\((1-z_p)b_{g,h}\) and all entries of \(W_{R,p,y}\), whose
\(p\)-coordinate is zero by construction. In particular,
\(T((1-z_p)b_{g,h})=T(b_{g,h})\). For \(T|_{E_0}\), the error
\(\varepsilon\) in Theorem~\ref{thm:finite} is therefore at most
\(\delta+\eta\), and \(\|(T|_{E_0})_k\|\le\|\Phi\|\).
With \(F=\{q:q\ne p,\ q\text{ an odd prime}\}\) in
Theorem~\ref{thm:finite}, we obtain
\[
 (1-\delta-\eta)\sqrt R\le 2L\|\Phi\|.
\]
Since \(\eta>0\) is arbitrary, we have
\[
 (1-\delta)\sqrt R\le 2L\|\Phi\|.
\]
\end{proof}

\begin{theorem}\label{thm:ideal}
There is a separable \(C^*\)-algebra \(\mathcal A\subset B(H)\) which
contains \(K(H)\) as a closed two-sided ideal and admits no bounded linear
projection onto \(K(H)\).
\end{theorem}

\begin{proof}
Both algebras generating \(\mathcal A\) in~\eqref{eq:A} are separable, so
\(\mathcal A\) is separable. Since \(K(H)\) is an ideal in \(B(H)\) and is
contained in \(\mathcal A\), it is a closed two-sided ideal of \(\mathcal A\).
Suppose that \(\mbox{\(P\colon\mathcal A\to K(H)\)}\) is a bounded projection.
Then \(\Phi=\mathrm{id}_{\mathcal A}-P\) vanishes on \(K(H)\) and satisfies
\(\pi(\Phi(a))=\pi(a)\) for all \(a\in\mathcal A\). With \(\delta=0\) in
Proposition~\ref{prop:lower}, we obtain \(\|\Phi\|\ge\sqrt R/(2L)\) for every \(R\),
contradicting the boundedness of \(\Phi\). Thus there is no bounded linear
projection from \(\mathcal A\) onto \(K(H)\).
\end{proof}

\begin{corollary}\label{cor:msep}
For every separable infinite-dimensional Hilbert space \(H\), there is a
separable unital \(C^*\)-algebra \(\widetilde{\mathcal A}\) with
\(K(H)\subset\widetilde{\mathcal A}\subset B(H)\) such that
\(\mathrm{id}_{K(H)}\) has no bounded linear extension from
\(\widetilde{\mathcal A}\) into \(K(H)\). In particular, \(K(H)\)
fails the MSEP.
\end{corollary}

\begin{proof}
Because the Hilbert space of Theorem~\ref{thm:ideal} may be identified
unitarily with \(H\),
\(K(H)\subset\mathcal A\subset B(H)\). Let
\(\widetilde{\mathcal A}=C^*(\mathcal A,I_H)\). Adjoining the identity
preserves separability. A bounded linear extension of
\(\mathrm{id}_{K(H)}\) from \(\widetilde{\mathcal A}\) into \(K(H)\)
would therefore restrict to a bounded projection from \(\mathcal A\)
onto \(K(H)\). This contradicts Theorem~\ref{thm:ideal}.

The identity on \(K(H)\) is completely contractive, so its failure to
extend boundedly proves the last assertion.
\end{proof}

\begin{corollary}\label{cor:calkin}
Let \(\widetilde{\mathcal A}\) be as in Corollary~\ref{cor:msep}, and let
\(\pi\colon B(H)\to B(H)/K(H)\) be the Calkin quotient. The inclusion of
\(\pi(\widetilde{\mathcal A})\) in the Calkin algebra has no bounded linear
lifting to \(B(H)\). The sequence
\[
 0\longrightarrow K(H)\longrightarrow\widetilde{\mathcal A}
 \xrightarrow{\,\pi\,}\pi(\widetilde{\mathcal A})\longrightarrow 0
\]
does not split as a sequence of Banach spaces, and
\(\pi(\widetilde{\mathcal A})\) fails the bounded approximation property.
\end{corollary}

\begin{proof}
Because \(K(H)\subset\widetilde{\mathcal A}\),
\(\pi^{-1}(\pi(\widetilde{\mathcal A}))=\widetilde{\mathcal A}\).
A bounded linear lifting \(s\) of the inclusion of
\(\pi(\widetilde{\mathcal A})\) would therefore take values in
\(\widetilde{\mathcal A}\). The map \(P(a)=a-s(\pi(a))\) would then be
a bounded projection from \(\mathcal A\) onto \(K(H)\).
This contradicts Theorem~\ref{thm:ideal}. Hence the sequence does not split.

The bounded approximation property means pointwise norm
approximation of the identity by uniformly bounded finite-rank maps.
By Ando's lifting theorem, a quotient map of \(C^*\)-algebras has a
bounded linear section when the quotient is separable and has the bounded
approximation property \cite{Ando}. The quotient map
\(\pi\colon\widetilde{\mathcal A}\to\pi(\widetilde{\mathcal A})\) admits no
bounded linear section, so \(\pi(\widetilde{\mathcal A})\) fails the bounded
approximation property.
\end{proof}

\begin{theorem}\label{thm:main}
Let \(H\) be a separable infinite-dimensional Hilbert space. For every
finite \(\lambda\ge 1\), the operator space \(\Max(B(H))\) is not
\(\lambda\)-locally reflexive.
\end{theorem}

\begin{proof}
Suppose that \(\Max(B(H))\) is \(\lambda\)-locally reflexive for some finite
\(\lambda\ge1\). Let \(\widetilde{\mathcal A}\) be as in Corollary~\ref{cor:msep}.
Since \(\widetilde{\mathcal A}\) is separable, so is
\(\pi(\widetilde{\mathcal A})\).

By Pisier's theorem \cite[Theorem~18.13]{PisierBook},
every bounded linear map from a separable Banach space into \(B(H)/K(H)\)
admits a bounded linear lifting to \(B(H)\).
The inclusion of \(\pi(\widetilde{\mathcal A})\) into \(B(H)/K(H)\) is such a
map, so a bounded linear lifting would exist.
This contradicts Corollary~\ref{cor:calkin}.
Hence \(\Max(B(H))\) is not \(\lambda\)-locally reflexive.
\end{proof}

\begingroup
\small

\medskip
\noindent
\begin{tabular}{@{}l@{}}
Yafei Zhao\\
Department of Mathematics\\
Zhejiang International Studies University\\
Hangzhou 310023, China\\
E-mail address: \href{mailto:yfzhao@zisu.edu.cn}{yfzhao@zisu.edu.cn}\\[1.2ex]
Zhe Dong\\
School of Mathematical Sciences\\
Zhejiang University\\
Hangzhou 310027, China\\
E-mail address: \href{mailto:dongzhe@zju.edu.cn}{dongzhe@zju.edu.cn}\\
Corresponding author.\\[1.2ex]
Jicheng Tao\\
Department of Mathematics\\
China Jiliang University\\
Hangzhou 310018, China\\
E-mail address: \href{mailto:taojc@cjlu.edu.cn}{taojc@cjlu.edu.cn}
\end{tabular}
\endgroup

\end{document}